\newif\ifSpringer
\IfFileExists{sn-jnl.cls}{\Springertrue}{\Springerfalse}
\ifSpringer
  \documentclass[pdflatex,sn-mathphys-ay]{sn-jnl}
\else
  \documentclass[10pt,a4paper,twoside]{article}
  \usepackage[textwidth=31pc,textheight=194.25mm,top=26mm]{geometry}
  \usepackage[authoryear,round]{natbib}
  \setcitestyle{aysep={}}
\fi
\usepackage[T1]{fontenc}
\usepackage{lmodern,amsmath,amssymb,amsthm,booktabs}
\usepackage{tikz,microtype,needspace}
\ifSpringer
  \theoremstyle{thmstyleone}
\else
  \usepackage{hyperref}
  \theoremstyle{plain}
\fi
\newtheorem{theorem}{Theorem}[section]
\newtheorem{lemma}[theorem]{Lemma}
\newtheorem{proposition}[theorem]{Proposition}
\newtheorem{corollary}[theorem]{Corollary}
\numberwithin{equation}{section}
\hypersetup{hidelinks,bookmarksnumbered=true,
  pdfauthor={Haibo Chen, Yang Chen, Yucai Su, Yuezhu Wu},
  pdftitle={Finite character and dimension formulas for the periplectic Lie superalgebra},
  pdfsubject={Finite-dimensional integrable representations of the periplectic Lie superalgebra}}
\newcommand{\C}{\mathbb C}
\newcommand{\Z}{\mathbb Z}
\newcommand{\g}{\mathfrak g}
\newcommand{\pe}{\mathfrak p}
\newcommand{\gl}{\mathfrak{gl}}
\newcommand{\D}{\mathcal D}
\newcommand{\cF}{\mathcal F}
\newcommand{\cI}{\mathcal I}
\newcommand{\eps}{\varepsilon}
\newcommand{\Alt}{\mathcal A}
\newcommand{\wt}[1]{\lvert #1\rvert}
\newcommand{\one}{\mathbf 1}
\DeclareMathOperator{\ch}{ch}
\DeclareMathOperator{\sgn}{sgn}
\DeclareMathOperator{\sort}{sort}
\DeclareMathOperator{\Coind}{Coind}
\DeclareMathOperator{\GL}{GL}
\DeclareMathOperator{\CapSet}{Cap}
\DeclareMathOperator{\Mat}{Mat}
\newcommand{\doiurl}[1]{\url{https://doi.org/#1}}
\newcommand{\FirstAddress}{Jimei University, Xiamen, Fujian, China}
\newcommand{\SecondAddress}{Suzhou University of Technology, Changshu, Jiangsu, China}

\newcommand{\PaperTitle}{Finite character and dimension formulas for the
periplectic Lie superalgebra}
\newcommand{\PaperAbstract}{%
We give finite formulas for the ordinary character and dimension of
each simple finite-dimensional module over the periplectic Lie
superalgebra $\pe(n)$ whose even action integrates to the general
linear group. Inverting the decomposition rule for thin Kac modules
directly can require an infinite series. We modify the Weyl numerator
by retaining only the odd factors joining distinct maximal strings
of consecutive entries of the shifted highest weight. We prove that
in the expansion of the resulting quotient into simple characters
every string starts at one of the original starting positions.
For a weight with $k$ strings this reduces the inversion to at most
$\binom{n+k-1}{k-1}$ diagrams, independently of the gaps between
strings. A perfect matching in the cap diagram gives a signed product
for each nonzero transition coefficient. The resulting character
formula is a finite Weyl--Kac-type sum in which the odd denominators
involve disjoint pairs of indices. Specializing at the identity gives
a finite sum of signed Weyl dimension products with the same
transition data.}
\newcommand{\PaperKeywords}{Periplectic Lie superalgebra, irreducible character,
Weyl character formula, dimension formula, thin Kac module, cap diagram}

\begin{document}
\ifSpringer
  \title[Characters and dimensions for the periplectic Lie superalgebra]{\PaperTitle}
  \author[1]{\fnm{Haibo} \sur{Chen}}
  \author[1]{\fnm{Yang} \sur{Chen}}
  \author[1]{\fnm{Yucai} \sur{Su}}
  \author[2]{\fnm{Yuezhu} \sur{Wu}}
  \affil[1]{\FirstAddress}
  \affil[2]{\SecondAddress}
  \abstract{\PaperAbstract}
  \maketitle
\else
  \title{\PaperTitle}
  \author{Haibo Chen$^{1}$, Yang Chen$^{1}$, Yucai Su$^{1}$ and Yuezhu Wu$^{2}$\\[4pt]
          \small $^{1}$\FirstAddress\\
          \small $^{2}$\SecondAddress}
  \date{}
  \maketitle
  \begin{abstract}
  \PaperAbstract\par\medskip
  \end{abstract}
\fi

\section{Introduction}\label{sec:intro}

For the periplectic Lie superalgebra $\pe(n)$, \citet{BDE} express each
thin Kac character as a multiplicity-free sum of simple characters.
How can one reverse this rule to compute a simple character from its
highest weight? Even the trivial module can require an infinite series
of thin Kac characters.

Consider $\pe(2)$ and let $p=x_1x_2$, where $x_1,x_2$ are the diagonal
weight variables. The thin Kac module of weight $(a,a)$ has character
$p^a(1+p)$. Hence
\[
 \sum_{a=0}^m(-1)^a p^a(1+p)=1-(-p)^{m+1}.
\]
In the completion by total degree the sum tends to $1$. Every thin Kac
character in rank two vanishes at
$x_2=-x_1^{-1}$. No finite linear combination of them can give the
character $1$. At $x_1=x_2=1$ the partial sums alternate between $2$
and $0$, so termwise evaluation fails to recover the dimension.

Our approach is to change the odd factors in the Weyl numerator before
inverting the decomposition rule. To a weakly increasing integral
highest weight we associate a diagram by adding $0,1,\ldots,n-1$ to
its successive coordinates and marking the resulting integers. The
constant blocks of the weight become maximal strings of consecutive
dots, which we call \emph{runs}. We retain an odd factor precisely
when its two indices lie in different runs. For a constant weight
this removes all odd factors, as required by the rank-two example.
For a strictly increasing weight it retains the full thin Kac character.

The main result, Theorem~\ref{thm:main}, gives a finite Weyl--Kac-type
sum for the ordinary character and a finite sum of products for the
ordinary dimension. The Weyl group is the symmetric group of the even
part. Both formulas use the same integers, computed from the highest
weight alone. The key to finiteness is that in the simple character
expansion of each modified Weyl quotient, a run may disappear or
change length, but no run can begin at a new position. If the
original diagram has $k$ runs, at most $\binom{n+k-1}{k-1}$ diagrams
are needed, regardless of the sizes of the gaps. Theorem~\ref{thm:matching}
computes each transition coefficient by a signed product. Its proof
explains the restriction on run starts.

For the general linear and orthosymplectic Lie superalgebras,
\citet{GH} express simple characters as finite sums of Euler characters
and derive dimension formulas. For $\pe(n)$, the thin denominator
identity of \citet{HIR} gives the alternating expression needed for
one run. A related two-block numerator occurs in a parabolic Euler
characteristic of \citet{IRS}. In a
\href{https://www.mathematics.uni-bonn.de/hcm/assets/book-of-abstracts_workshop-represenstations-of-supergroups.pdf\#page=4}{2024 talk in Bonn},
S.~Reif announced joint work with M.~S.~Im on finite character
formulas for $\pe(n)$ based on the same decomposition numbers.
Here we determine the transition coefficients for arbitrary runs by
combining the denominator identity with the cap diagrams introduced
by \citet{ES} in their work on superdimension. In our setting the
two choices on each matched edge contribute opposite signs. Their
cancellation determines which runs can occur in an ordinary character
calculation.

Section~\ref{sec:thin} recalls the two descriptions of a thin Kac
character. Section~\ref{sec:runs} expands the modified Weyl numerators
by pairing consecutive exponents. In Section~\ref{sec:match} we sum
over the cap choices and prove the support restriction.
Section~\ref{sec:formulas} gives the two finite formulas, proves them
by inversion and specialization, and works out examples.

\section{Thin Kac modules and cap diagrams}\label{sec:thin}

\subsection{Weights and ordinary characters}

We work over $\C$ and use the realization
\[
 \g=\pe(n)=
 \left\{\begin{pmatrix}X&Y\\ Z&-X^t\end{pmatrix}
 : X,Y,Z\in\Mat_n(\C),\quad Y^t=Y,\quad Z^t=-Z\right\}.
\]
Here $n\ge1$, and the blocks $Z,X,Y$ have degrees $-1,0,1$,
respectively. The even part is $\g_0\simeq\gl(n)$.
We consider finite-dimensional $\g$-modules whose restriction to
$\g_0$ integrates to $\GL(n)$, with even morphisms. We choose the
Borel $\mathfrak b_0\oplus\g_{-1}$, where the positive even roots
are $\eps_j-\eps_i$ for $i<j$ and $\eps_i$ reads the $i$th diagonal
entry of $X$. As in \citet{ES}, a dominant integral weight satisfies
$\lambda_1\le\cdots\le\lambda_n$. Write $L_n(\lambda)$ for the simple
module with an even highest weight vector of weight $\lambda$.

Put $x_i=e^{\eps_i}$, $x^\nu=\prod_i x_i^{\nu_i}$ and
$\wt{\nu}=\sum_i\nu_i$. We use the ordinary character
\[
 \ch V=\sum_{\nu\in\Z^n}
  \bigl(\dim V_{\nu,\bar0}+\dim V_{\nu,\bar1}\bigr)x^\nu .
\]
Parity change preserves this character. Set
\[
 \rho=(0,1,\ldots,n-1),\qquad
 \D_n=\{D=(d_1,\ldots,d_n)\in\Z^n:d_1<\cdots<d_n\}.
\]
The map $\lambda\mapsto\lambda+\rho$ identifies dominant integral
weights with $\D_n$. We regard $D$ as an ordered list or as its set of
dots and write $L_D=L_n(D-\rho)$. For lists of equal length we write $B\preceq C$ if $b_i\le c_i$
for all $i$, and $B\prec C$ if also $B\ne C$. Write $\sort$ for
increasing rearrangement. Sorting two lists preserves a termwise inequality. Indeed, if the
second list has at least $i$ entries at most $t$, so does the first.

For the action $w(x_i)=x_{w(i)}$ of $S_n$, set
\begin{equation}\label{eq:weyl}
 \Alt(f)=\sum_{w\in S_n}\sgn(w)w(f),\quad
 \Delta=\Alt(x^\rho)=\prod_{i<j}(x_j-x_i),\quad
 P=\prod_{i<j}(1+x_ix_j).
\end{equation}
Let $V_0(\mu)$ be the simple $\gl(n)$-module of highest weight $\mu$.
Make it a module over $\g_0\oplus\g_1$ by letting $\g_1$ act trivially.
The thin Kac module with label $D$ is
\[
 \nabla_D=\Coind_{\g_0\oplus\g_1}^{\g}V_0(D-\rho).
\]
The Poincar\'e--Birkhoff--Witt theorem gives
$\nabla_D|_{\g_0}\simeq\bigwedge(\g_{-1}^*)\otimes V_0(D-\rho)$.
Indeed the lower left block is odd and abelian, and coinduction
dualizes its exterior algebra. The action of a diagonal $X$ on $Z$
is $-X^t Z-ZX$. Thus $\g_{-1}^*$ has the weights $\eps_i+\eps_j$,
one for each $i<j$. The even Weyl formula now gives
\begin{equation}\label{eq:thin}
 \ch\nabla_D=P\,\frac{\Alt(x^D)}{\Delta}.
\end{equation}
In exterior degree $d$ the total weight degree is
$\wt D-\binom n2+2d$. We will use the lower bound on this degree
when rearranging a series of thin Kac characters.

\subsection{Cap choices and decomposition numbers}\label{subsec:caps}

Process the dots of $C\in\D_n$ from left to right. Join each dot to
the nearest unused vacant integer to its left. Write $c=(\ell_c,r_c)$
for such a cap, with $r_c$ the dot, and let $\CapSet(C)$ denote the
set of caps. This is the cap construction of \citet{ES}. The caps do
not cross. In fact, if $\ell_c<\ell_d<r_c<r_d$, the position $\ell_d$
would have been available and closer than $\ell_c$ at the step $r_c$.

The maximal caps strictly inside $c$ are its \emph{children}. Joining
each child to its parent gives a forest $\cF(C)$ with the outermost
caps as roots. Every dot inside $c$ has its partner inside $c$ by
noncrossing. Every vacancy inside $c$ has already been used when
$r_c$ is processed. Hence the closed intervals of the children
partition the integers strictly between $\ell_c$ and $r_c$. In
particular, if $m_c$ counts all caps inside $c$, including $c$, then
\begin{equation}\label{eq:width}
 r_c-\ell_c=2m_c-1 .
\end{equation}
A leaf is a short cap $(t-1,t)$. Its right endpoint is the first dot
of a run, and every run begins at such an endpoint.

For each cap $c$ define its set of choices by
\begin{equation}\label{eq:choices}
 X_c=\{r_c\}\cup\{\ell_d:d\text{ is a child of }c\},\qquad
 T(C)=\{\sort((u_c)_c):u_c\in X_c\}.
\end{equation}
The sets $X_c$ are disjoint. Each right endpoint belongs to its own set
and the left endpoint of a nonroot cap belongs to the set of its
parent. No other positions occur. We call $c$ the \emph{owner} of
each position in $X_c$. Thus a member of $T(C)$ determines all the
choices uniquely. Since $u_c\le r_c$, we have $D\preceq C$ for
$D\in T(C)$.

\begin{figure}[htbp]
\centering
\begin{tikzpicture}[x=1.18cm,y=.74cm,line width=.65pt]
 \draw (-2.42,0)--(5.42,0);
 \foreach \l/\r/\hgt in {-2/5/2.77,-1/0/.65,1/4/1.59,2/3/.65}{
   \draw (\l,0) .. controls (\l,\hgt) and (\r,\hgt) .. (\r,0);
 }
 \foreach \x in {-2,...,5}{
   \draw[fill=white] (\x,0) circle[radius=2.1pt];
   \node[below=4pt,font=\small] at (\x,0) {$\x$};
 }
 \foreach \x in {0,3,4,5}{\fill (\x,0) circle[radius=2.1pt];}
 \foreach \x in {-1,1,5}{\draw[line width=.85pt] (\x,0) circle[radius=4.5pt];}
\end{tikzpicture}
\caption{Caps of $(0,3,4,5)$. Solid dots mark the diagram.
The rings mark the three choices for the outermost cap $(-2,5)$}
\label{fig:caps}
\end{figure}
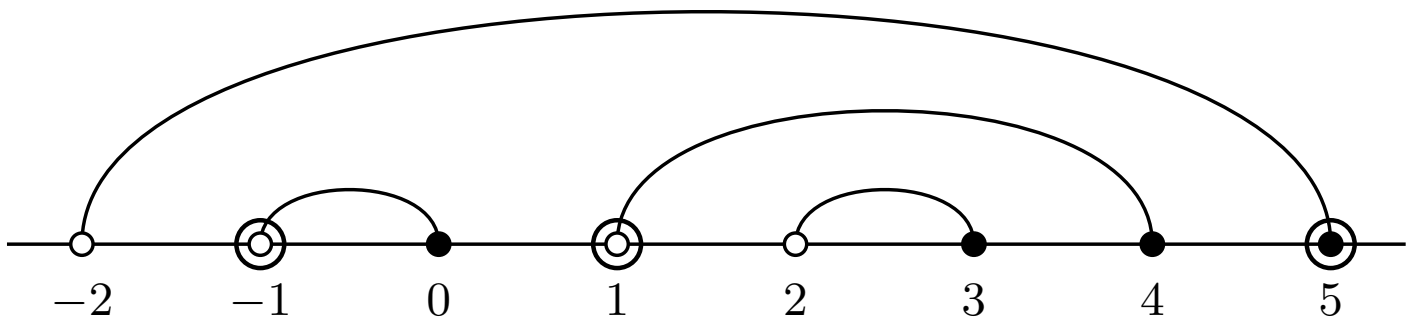

For example, Fig.~\ref{fig:caps} shows $C=(0,3,4,5)$. In order of
increasing right endpoint the choice sets are
\[
 \{0\},\qquad \{3\},\qquad \{2,4\},\qquad \{-1,1,5\}.
\]
The choices $(0,3,4,1)$ give the diagram $(0,1,3,4)$.

In these conventions the decomposition theorem of
\citet[Theorem~6.3.3]{BDE} reads
\begin{equation}\label{eq:decomposition}
 \ch\nabla_D=\sum_{\substack{C\in\D_n\\D\in T(C)}}\ch L_C .
\end{equation}
To check the direction of the test, reverse both the decreasing
coordinates used there and their shift $(n-1,\ldots,0)$. This
preserves the set of dots.
Write $g(u)=1$ at a dot of $C$ and $g(u)=-1$ at a vacancy.
By the solid arrow rule of \citet[Sect.~6.2]{BDE}, an arrow from
$j=r_c$ can end at $i<j$ precisely when
\[
 \sum_{u=i}^{j-1}g(u)=0,\qquad
 \sum_{u=v}^{j-1}g(u)\ge0\quad(i<v<j).
\]
On the interval of each child the sum is zero. On every nonempty
proper suffix it is positive, since all left endpoints in the suffix
are paired there and the child's own right endpoint has its partner
outside. Scanning left from $j-1$, one therefore returns to zero
exactly at the left endpoints of the children. The next step at
$\ell_c$ gives $-1$. Allowing the dot to stay at $j$ gives $X_c$,
as asserted. The decomposition rule identifies parity shifts, which
is consistent with ordinary characters. For fixed $C$, the set $T(C)$
thus lists the thin Kac labels that contribute to $L_C$.

\section{Weyl sums associated with runs}\label{sec:runs}

\subsection{The modified numerator}

Let $B=(b_1,\ldots,b_n)\in\D_n$. Write $s_1<\cdots<s_k$ for the
starts of its runs and $r_1,\ldots,r_k$ for their lengths. Thus
\[
 S(B)=\{b\in B:b-1\notin B\}=\{s_1,\ldots,s_k\},\qquad
 B=\bigcup_{a=1}^k\{s_a,\ldots,s_a+r_a-1\}.
\]
Separate the pairs of indices into two sets
\[
 J_B=\{(i,j): i<j,\ b_j-b_i=j-i\},\qquad
 E_B=\{(i,j): i<j,\ b_j-b_i>j-i\}.
\]
Here and below the indices lie between $1$ and $n$. A pair belongs
to $J_B$ precisely when its two dots are in the same run. If
$B=\mu+\rho$, the condition for $E_B$ is simply $\mu_i<\mu_j$.
Define
\begin{align}
 Q_B&=\frac{1}{\Delta}\Alt\left(x^B
                 \prod_{(i,j)\in E_B}(1+x_ix_j)\right),\label{eq:Q}\\
 H_B&=\frac{\Delta Q_B}{P}
     =\Alt\left(\frac{x^B}{\prod_{(i,j)\in J_B}(1+x_ix_j)}\right).
       \label{eq:H}
\end{align}
The second equality uses the symmetry of $P$. In the first line the
product must be taken \emph{inside} the alternation. The quotient $Q_B$
is a symmetric Laurent polynomial over $\Z$. Indeed, after a common
monomial shift by a power of $x_1\cdots x_n$, the numerator is an
alternating polynomial divisible by each of the distinct prime factors
$x_j-x_i$ of $\Delta$.

For instance, $B=(0,1,3,4)$ gives
\[
 Q_B=\frac{1}{\Delta}\Alt\left(
  x_2x_3^3x_4^4\prod_{i=1}^2\prod_{j=3}^4(1+x_ix_j)\right),
 \qquad J_B=\{(1,2),(3,4)\}.
\]
For a related example let $n=2h+1$ with $h\ge1$ and take
$\mu=(0,a,\ldots,a)$ with $a>0$. In this case $E_{\mu+\rho}$ consists of the pairs $(1,j)$
with $j>1$. Replacing $1+x_1x_j$ by $1-x_1x_j$ in \eqref{eq:Q}
gives the Euler characteristic in the proof of
\citet[Proposition~4.1.2]{IRS} after reversal of coordinates. Indeed,
$\prod_{i<j}(1-x_i/x_j)=\Delta/x^\rho$, so permutation of the even
denominator supplies the alternating signs.

\subsection{Disjoint pairs in the denominator}\label{subsec:disjoint}

We use the thin denominator identity of
\citet[Theorem~3.1]{HIR} in ordinary character variables.
We give the calculation because the normalization for odd run
lengths affects the signs of the transition coefficients.

For $r=2q+\delta$, $\delta\in\{0,1\}$, put
\[
 K_r=\{(\delta+2j-1,\delta+2j):1\le j\le q\}.
\]
Define $\gamma^{(r)}$ by putting $(\delta,\delta+1)$ on each of these
pairs and $0$ at the first position if $\delta=1$. For instance,
$\gamma^{(4)}=(0,1,0,1)$ and $\gamma^{(5)}=(0,1,2,1,2)$.
Write $\Alt_r$ for alternation in $y_1,\ldots,y_r$.

\begin{lemma}[One run]\label{lem:run}
For every $r\ge1$,
\begin{equation}\label{eq:run}
 \prod_{1\le i<j\le r}\frac{y_j-y_i}{1+y_i y_j}
 =\frac{1}{q!}\Alt_r\left(
     \frac{y^{\gamma^{(r)}}}{\prod_{(i,j)\in K_r}(1+y_i y_j)}
                           \right).
\end{equation}
\end{lemma}
\begin{proof}
Let $F$ be the alternant on the right before division by $q!$,
and put $P_r=\prod_{i<j}(1+y_i y_j)$. We first show that the
alternating polynomial $P_r F$ has degree at most $r-1$ in each
variable. For even $r$, every variable is in one pair, so at most
$r-2$ factors involving it remain after clearing denominators. The
monomial adds at most one.

For odd $r$, the first variable is unpaired. On a pair with variables
$u,v$ write
\[
 \frac{uv^2}{1+uv}=v-\frac{v}{1+uv}.
\]
Every term using the first summand on any pair is independent of
both $u$ and the unpaired variable, so their transposition kills its
alternant. The remaining term has the same degree bound on paired
variables as in even rank, and the unpaired variable occurs only in
the $r-1$ factors of $P_r$ that contain it.

It follows that $P_r F$ is a constant multiple of
$\Delta_r=\prod_{i<j}(y_j-y_i)$, since $\Delta_r$ divides $P_r F$
and has degree $r-1$ in each variable. To find the constant, expand
the original paired factors before clearing denominators. Each has the expansion
\[
 \frac{u^\delta v^{\delta+1}}{1+uv}
   =\sum_{a\ge0}(-1)^a u^{\delta+a}v^{\delta+a+1}.
\]
The coefficient of $y_1^0y_2^1\cdots y_r^{r-1}$ in $F$ comes from
partitioning $\delta,\ldots,r-1$ into consecutive pairs. The shifts
are $0,2,\ldots,2q-2$ in any order. All are even, and exchanging two
pairs is an even permutation. The coefficient is therefore $q!$.
Since $P_r$ has constant term $1$ and $F$ is a constant times
$\Delta_r/P_r$, this coefficient is the desired constant.
\end{proof}

For the runs of $B$ write $r_a=2q_a+\delta_a$, with
$\delta_a\in\{0,1\}$. Set
\begin{equation}\label{eq:blocks}
 O_B=\{s_a:\delta_a=1\},\qquad
 f_B=\prod_{a=1}^k q_a!,\qquad q=\sum_{a=1}^k q_a .
\end{equation}
Let $K_B$ be the union of the pairs $K_{r_a}$ translated to the
index positions of their respective runs. Let $\gamma_B$ be the
concatenation of the lists $s_a\one+\gamma^{(r_a)}$, where
$\one$ denotes a list of ones of the required length. For example,
\[
 \begin{aligned}
 B&=(0,1,2,3,5,6,7), &\gamma_B&=(0,1,0,1,5,6,7),\\
 K_B&=\{(1,2),(3,4),(6,7)\}, & f_B&=2 .
 \end{aligned}
\]
First alternate in the variables of each run in \eqref{eq:H}.
For a run starting at $s$ of length $r$, this gives the left side
of \eqref{eq:run} times $(y_1\cdots y_r)^s$. Substituting the
right side and summing with signs over the shuffles of the runs gives
\begin{equation}\label{eq:paired}
 H_B=\frac{1}{f_B}\Alt\left(
       \frac{x^{\gamma_B}}{\prod_{(i,j)\in K_B}(1+x_ix_j)}\right).
\end{equation}
Indeed, the images of the consecutive blocks under a permutation
determine the shuffle. The order of the images within each block
then determines the internal permutation, so every term occurs once.

\subsection{From exponent pairs to simple characters}

Work in the ring of series $\sum_{d\ge d_0}p_d$, where $d_0\in\Z$
and each $p_d$ is a finite Laurent polynomial homogeneous of total
degree $d$. This is a domain, by considering the lowest nonzero
homogeneous parts. Expand each reciprocal in nonnegative powers of
$x_ix_j$. For $D\in\D_n$ put
\begin{equation}\label{eq:hM}
 h_B(D)=[x^D]H_B,\qquad
 M_{B,C}=\sum_{D\in T(C)}h_B(D).
\end{equation}

\begin{lemma}[Labeled pairs]\label{lem:pairs}
The coefficient $h_B(D)$ is zero unless $O_B\subseteq D$ and the
increasing list of $D\setminus O_B$ has the form
\begin{equation}\label{eq:pairlist}
 (p_1,p_1+1,\ldots,p_q,p_q+1).
\end{equation}
Label each pair $(p,p+1)$ by a start $s_a\le p$, using the label
$s_a$ exactly $q_a$ times. If there is no such labeling, $h_B(D)=0$.
Otherwise, with $N_a=\#\{j:p_j\ge s_a\}$, we have
\begin{equation}\label{eq:h}
 h_B(D)=(-1)^{(\wt D-\wt B)/2}
       \prod_{a=1}^k\binom{N_a-\sum_{b>a}q_b}{q_a}.
\end{equation}
The product is the number of labelings.
\end{lemma}
\begin{proof}
In \eqref{eq:paired}, a run of odd length forces a singleton $s_a$.
Each pair of positions in this run or in an even run contributes
exponents
\[
 (p,p+1),\quad p=s_a+\delta_a+u,\quad u\ge0,
 \qquad\text{with sign }(-1)^u.
\]
Repeated exponents vanish under alternation. Once the singletons have
been removed, the least remaining exponent can only be paired with
its successor. Continuing gives \eqref{eq:pairlist} uniquely.
When $\delta_a=1$, a remaining pair cannot contain the already used
$s_a$, so the condition $p\ge s_a$ implies $p\ge s_a+1$.

For each labeling the $q_a$ pairs with label $s_a$ can be assigned to
the $q_a$ positions for pairs in $q_a!$ ways. These factors cancel
$f_B$ in \eqref{eq:paired}. Sorting never separates the members of
a consecutive pair. Passing such a pair across another entry is an
even permutation, and the singletons are already in increasing order.
Thus no sign comes from sorting. Finally
\[
 \wt B-\wt{\gamma_B}=2\sum_a q_a(q_a-1),\qquad
 \wt D-\wt{\gamma_B}=2\sum u .
\]
Since $q_a(q_a-1)$ is even, the common sign is the one in
\eqref{eq:h}. Assign the labels in decreasing order of $s_a$.
Of the $N_a$ eligible pairs, precisely $\sum_{b>a}q_b$ have already
been used. This proves the product formula, with zero choices
whenever fewer than $q_a$ pairs remain available.
\end{proof}

For example, let $B=(0,1,3,4)$ and $D=(3,4,5,6)$. Both pairs are
eligible for the label $3$, and the other label is $0$. The two
assignments have sign $(-1)^{(18-8)/2}=-1$, giving $h_B(D)=-2$.

\begin{proposition}\label{prop:transition}
In the completion by total degree,
\begin{equation}\label{eq:transition}
 Q_B=\sum_{C\in\D_n}M_{B,C}\ch L_C .
\end{equation}
Moreover $M_{B,B}=1$ and $M_{B,C}=0$ unless $B\preceq C$.
\end{proposition}
\begin{proof}
By \eqref{eq:H}, the exponents before alternation are obtained from
$B$ by adding nonnegative integers to pairs of coordinates. Sorting
shows that $h_B(D)\ne0$ implies $B\preceq D$. The constant terms
of all reciprocal factors give $h_B(B)=1$, since every other term
raises the total degree. Together with $D\preceq C$ for $D\in T(C)$
and $C\in T(C)$, these observations give the two assertions about
$M_{B,C}$.

Since $H_B$ is alternating, each orbit of distinct exponents has a
unique increasing representative and repeated exponents contribute
zero. Grouping by orbits and applying \eqref{eq:thin} and
\eqref{eq:decomposition} gives
\begin{align*}
 \Delta Q_B
 &=P\sum_D h_B(D)\Alt(x^D)
   =\Delta\sum_D h_B(D)\ch\nabla_D
   =\Delta\sum_C\left(\sum_{D\in T(C)}h_B(D)\right)\ch L_C .
\end{align*}
For total degrees at most $d$ in the character sum, only those $D$
with $D\succeq B$ and $\wt D\le d+\binom n2$ can enter. There are
finitely many such lists, and each $\nabla_D$ has finite length.
All weights of its constituents occur in $\nabla_D$. This justifies
the rearrangement, and cancellation of $\Delta$ proves
\eqref{eq:transition}.
\end{proof}

\section{Cap matchings and finite support}\label{sec:match}

It remains to sum $h_B(D)$ over $T(C)$. We keep the runs of $B$ fixed
and use the caps of $C$. A term in Lemma~\ref{lem:pairs} pairs two
consecutive integers. Their owners in the diagram of $C$ determine
an edge of $\cF(C)$.

\subsection{Consecutive positions}

\begin{lemma}\label{lem:edges}
If $v$ and $v+1$ both have owners, these owners are a child $d$ and
its parent $p$. For a given edge the only possibilities are
\begin{equation}\label{eq:LR}
 \mathsf L_d=(\ell_d,\ell_d+1),\qquad \mathsf R_d=(r_d,r_d+1).
\end{equation}
Both occur as choices, with owners $(p,d)$ and $(d,p)$, respectively.
\end{lemma}
\begin{proof}
If $v$ is vacant and has an owner $p$, then $v=\ell_d$ for some
child $d$ of $p$. The next integer is either $r_d$ or the left
endpoint of the first child of $d$. Its owner is $d$ in both cases.

Suppose $v=r_d$ is a dot. If $v+1$ is a dot, the cap ending there
encloses $d$, since all vacancies in $[\ell_d,r_d]$ are used.
If $v+1$ is a vacancy with an owner, that owner's cap contains
$v+1$ in its interior. Its left endpoint cannot be $v$, so it
contains $v$ as well and encloses $d$ by noncrossing. In either
case $d$ has a parent $p$. The partition of the interior of $p$
shows that $r_d+1$ is the left endpoint of the next child, or $r_p$
if $d$ is the last child. Hence $r_d+1\in X_p$. The same descriptions
give both choices in \eqref{eq:LR} for every child.
\end{proof}

\subsection{A product for the transition coefficients}

Each $s\in O_B$ must be chosen by its owner in $C$. If a singleton
has no owner or two singletons have the same owner, the prescribed
choices are impossible. Otherwise fix these choices and delete their
owners and all incident edges from $\cF(C)$. Denote the induced
forest by $\cF_{B,C}$. We keep the parent relations of the original
forest and add no edges.

A perfect matching meets each vertex exactly once. In a forest there
is at most one such matching. An isolated vertex rules it out, and
a vertex of degree one forces the edge to its unique neighbor.
Successive deletion of the two endpoints of a forced edge proves the
assertion. The empty forest has the empty matching.

Suppose that the fixed choices are possible and that the matching
exists. Let $U$ be the set of children on its edges. There are
$(n-\#O_B)/2=q$ such children. Define
\begin{align}
 I_d&=(\ell_d,r_d]\cap\Z,\qquad
 w_d=\sum_{a:\,s_a\in I_d}q_a
             -\#\{e\in U:I_e\subsetneq I_d\},\quad d\in U,
             \label{eq:weights}\\
 D_*&=\sort\left(O_B\ \cup\!
               \bigcup_{d\in U}\{r_d,r_d+1\}\right).\label{eq:star}
\end{align}
The list $D_*$ uses the right choice on every edge. Distinct edges
have disjoint owners, so $D_*\in T(C)$. Its coordinate sum has the
same parity as $\wt B$, since both lists consist of the same
singletons and $q$ consecutive pairs.

\begin{theorem}[Matching formula]\label{thm:matching}
The entry $M_{B,C}$ vanishes if the prescribed singleton choices
are impossible, if $\cF_{B,C}$ has no perfect matching, or if some
$w_d\le0$. In all other cases
\begin{equation}\label{eq:matching}
 M_{B,C}=(-1)^{(\wt{D_*}-\wt B)/2}\,
                 \frac{\prod_{d\in U}w_d}{f_B}.
\end{equation}
An empty product has value $1$.
\end{theorem}
\begin{proof}
A labeled term contributing to \eqref{eq:hM} consists of a choice
from every cap and a labeling of the pairs left after removing
$O_B$. The singleton choices are forced. By Lemma~\ref{lem:edges},
each of the other pairs joins two owners along an edge. Since every
remaining vertex supplies one integer, the edges form a perfect
matching. This proves the first two vanishing assertions.

Now fix the matching. Give its edges labels $s(d)$ from the multiset
containing $q_a$ copies of $s_a$ for every $a$. For the edge indexed
by $d$, the pair $\mathsf L_d$ is allowed if $s(d)\le\ell_d$, and $\mathsf R_d$
is allowed if $s(d)\le r_d$. Any allowed choices on distinct edges
can be made independently, since the sets $X_c$ are disjoint.
Conversely, a labeled diagram recovers its consecutive pairs uniquely
by Lemma~\ref{lem:pairs}. Their owners recover the matched edges,
so this procedure counts each labeled diagram once.

Replacing $\mathsf R_d$ by $\mathsf L_d$ decreases the sum of the exponents by
$2(r_d-\ell_d)$. By \eqref{eq:width} the half-difference is odd,
and the sign in \eqref{eq:h} changes. Thus the sum for the fixed
labels is
\begin{align}
 &(-1)^{(\wt{D_*}-\wt B)/2}
  \prod_{d\in U}\bigl(\one_{\{s(d)\le r_d\}}
                       -\one_{\{s(d)\le\ell_d\}}\bigr)
=
  (-1)^{(\wt{D_*}-\wt B)/2}
  \prod_{d\in U}\one_{\{s(d)\in I_d\}},\label{eq:cancel}
\end{align}
where $\one_{\{\cdot\}}$ denotes the indicator. In particular a label equal
to the left endpoint cancels, whereas one equal to the right
endpoint survives.

It remains to count assignments with $s(d)\in I_d$. Temporarily
distinguish the copies of each label. The intervals $I_d$ are
disjoint or nested. Process them in order of increasing length.
When $I_d$ is reached, each proper subinterval indexed by $U$
has used one copy from $I_d$. Every other earlier interval is
disjoint from it. Exactly $w_d$ choices remain, independently of
the previous assignments. A nonpositive $w_d$ precludes a full
assignment. Otherwise multiplication gives $\prod_d w_d$ choices.
Every copy is used, so forgetting the distinctions divides the count
by $\prod_a q_a!=f_B$. Together with \eqref{eq:cancel} this gives
\eqref{eq:matching}.
\end{proof}

\subsection{Which diagrams can occur?}

For a list $B$ write $B_\epsilon$ for the increasing sublist of its
entries congruent to $\epsilon$ modulo two. The parity here refers
to positions, independently of the parity of a run length.

\begin{corollary}[Finite support]\label{cor:support}
If $M_{B,C}\ne0$, then
\begin{align}
 S(C)&\subseteq S(B),\qquad
 0\le c_i-b_i\le 2n-2\quad(1\le i\le n),\label{eq:support}\\
 \#B_\epsilon&=\#C_\epsilon,\qquad
 B_\epsilon\preceq C_\epsilon \quad(\epsilon=0,1).\label{eq:parity}
\end{align}
In particular, \eqref{eq:transition} is a finite identity of Laurent
polynomials.
\end{corollary}
\begin{proof}
Take an assignment surviving \eqref{eq:cancel}. Label every fixed
vertex by its singleton and both ends of every matched edge by the
edge label. The label $\sigma(c)$ of any cap $c$ satisfies
\begin{equation}\label{eq:inside}
 \ell_c<\sigma(c)\le r_c .
\end{equation}
For a fixed vertex this follows from $X_c\subseteq I_c$, where
we use $I_c=(\ell_c,r_c]\cap\Z$ for any cap. For a matched child
it follows from
\eqref{eq:cancel}, and its parent's interval contains the child's
interval. If $t\in S(C)$, the short cap $(t-1,t)$ can therefore
carry only $t$. Every label is a start of $B$, proving the inclusion.

By \eqref{eq:width} and \eqref{eq:inside},
$0\le r_c-\sigma(c)\le2m_c-2\le2n-2$. Each $s_a$ occurs on
$2q_a+\delta_a=r_a$ vertices. The sorted list of labels is obtained
from $B$ by replacing each entry by the start of its run. Its $i$th
entry is at most $b_i$. Sorting the upper bounds for $r_c$ now gives
$c_i\le b_i+2n-2$. The lower bounds follow from
Proposition~\ref{prop:transition}.

For the parity assertions choose $D\in T(C)$ with $h_B(D)\ne0$.
In the run at $s_a$, keep the singleton if it is present and pair
the remaining dots of $B$ consecutively. The $j$th such pair begins
at $s_a+\delta_a+2(j-1)$. The $j$th pair of $D$ labeled $s_a$ begins
at least this far to the right, since these pairs are disjoint and
start at or after $s_a+\delta_a$. The even and odd members of a pair
$(p,p+1)$ are $2\lceil p/2\rceil$ and $2\lfloor p/2\rfloor+1$,
both nondecreasing in $p$. Sorting within each parity gives
$B_\epsilon\preceq D_\epsilon$ with equal lengths.

Finally the choice $u_c\in X_c$ is sent to $r_c$ in passing from $D$
to $C$. If $u_c$ is a child's left endpoint, then $r_c-u_c$ is
the sum of the sizes of that child's closed interval and those of
the children to its right. These sizes are even by \eqref{eq:width}.
Thus each position moves weakly to the right by an even amount.
This proves \eqref{eq:parity}. The coordinate bounds give finite
support, so the series identity is a polynomial identity in the
Laurent ring.
\end{proof}

The two restrictions have different uses. The inclusion of run starts
and the inequalities within each parity persist along a chain of
nonzero entries. The bound $2n-2$ applies to one transition and can
be used to discard individual entries before computing a matching.

For example, the two diagrams
\[
 B=(0,1,3,6,8),\qquad C=(0,3,4,8,9)
\]
satisfy $B\preceq C$ and $S(C)=\{0,3,8\}\subseteq S(B)$.
Each has three even dots and two odd dots. Their even sublists are
$B_0=(0,6,8)$ and $C_0=(0,4,8)$. The second even dot would have to
move from $6$ to $4$, so \eqref{eq:parity} gives $M_{B,C}=0$.
The same inequality excludes every chain of nonzero transitions
from $B$ to $C$.

\section{Finite character and dimension formulas}\label{sec:formulas}

\subsection{The coefficients}

Fix a dominant integral weight $\lambda$ and put $A=\lambda+\rho$.
For the rest of the paper we use the finite set
\begin{equation}\label{eq:index}
 \cI_A=\left\{B\in\D_n:
 \begin{array}{l}
 A\preceq B,\quad S(B)\subseteq S(A),\\
 \#B_\epsilon=\#A_\epsilon,\quad A_\epsilon\preceq B_\epsilon
                   \quad(\epsilon=0,1)
 \end{array}\right\}.
\end{equation}
To list its elements, let $t_1<\cdots<t_k$ be the starts of $A$.
For each weak composition $u_1+\cdots+u_k=n$ take the union of
the strings $t_a,\ldots,t_a+u_a-1$ for $u_a>0$. Keep only lists
in which successive nonempty strings are separated by a vacancy
and the inequalities and parity conditions in \eqref{eq:index}
hold. This procedure lists each diagram exactly once, since its
run lengths recover the composition. In particular
\begin{equation}\label{eq:bound}
 m:=\#\cI_A\le\binom{n+k-1}{k-1}.
\end{equation}

For $B\in\cI_A$ define the integer
\begin{equation}\label{eq:chain}
 a_{A,B}=
 \sum_{j=0}^{m-1}(-1)^j
 \sum_{\substack{A=B_0\prec B_1\prec\cdots\prec B_j=B\\
                  B_i\in\cI_A}}
          \prod_{i=1}^j M_{B_{i-1},B_i}.
\end{equation}
The term of length zero is $1$ for $B=A$ and $0$ otherwise.
All factors in \eqref{eq:chain} are given by the cap intervals
and run lengths of Theorem~\ref{thm:matching}. In particular the
definition involves no unknown simple characters.

\subsection{The main theorem and its proof}\label{subsec:main}

Recall that $E_B$ consists of the index pairs in different runs.
In each run of length $2q_a+\delta_a$ and start $s_a$, set aside
the first position if $\delta_a=1$ and pair the remaining positions
consecutively. These pairs form $K_B$. The vector $\gamma_B$ has
value $s_a$ at a position set aside and values
$(s_a+\delta_a,s_a+\delta_a+1)$ on each pair of that run.
Write $f_B=\prod_a q_a!$. For a subset $F\subseteq E_B$ put
\begin{equation}\label{eq:degree}
 d_i(F)=\#\{(u,v)\in F:i=u\text{ or }i=v\},\qquad
 d(F)=(d_1(F),\ldots,d_n(F)).
\end{equation}

\begin{theorem}[Finite character and dimension formulas]\label{thm:main}
Let $n\ge1$ and let $\lambda\in\Z^n$ satisfy
$\lambda_1\le\cdots\le\lambda_n$. Put
$A=\lambda+(0,1,\ldots,n-1)$. Use the index set \eqref{eq:index}
and the coefficients \eqref{eq:chain}. Write
$P=\prod_{i<j}(1+x_ix_j)$ and $\Delta=\prod_{i<j}(x_j-x_i)$.

\smallskip
\noindent\textup{(i)} The ordinary character of $L_n(\lambda)$ is
the finite Weyl--Kac-type sum
\begin{equation}\label{eq:character}
 \boxed{\displaystyle
 \ch L_n(\lambda)=
 \frac{P}{\Delta}\sum_{B\in\cI_A}\frac{a_{A,B}}{f_B}
 \sum_{w\in S_n}\sgn(w)\,
 w\!\left(\frac{x^{\gamma_B}}
              {\prod_{(i,j)\in K_B}(1+x_ix_j)}\right).}
\end{equation}
Equivalently, after clearing the odd denominators,
\begin{equation}\label{eq:polynomial}
 \ch L_n(\lambda)=
 \frac{1}{\Delta}\sum_{B\in\cI_A}a_{A,B}
 \sum_{w\in S_n}\sgn(w)\,
 w\!\left(x^B\prod_{(i,j)\in E_B}(1+x_ix_j)\right).
\end{equation}

\smallskip
\noindent\textup{(ii)} The ordinary dimension of $L_n(\lambda)$ is
\begin{equation}\label{eq:dimension}
 \boxed{\displaystyle
 \dim L_n(\lambda)=\sum_{B\in\cI_A}a_{A,B}
 \sum_{F\subseteq E_B}
 \prod_{1\le i<j\le n}
 \frac{b_j-b_i+d_j(F)-d_i(F)}{j-i}.}
\end{equation}
Each subset is counted once. The differences in the numerator are
signed, and a repeated entry of $B+d(F)$ gives a zero summand.
\end{theorem}

\begin{proof}
Order $\cI_A$ by increasing coordinate sum, breaking ties
lexicographically. Its first element is $A$. If $B\in\cI_A$ and
$M_{B,C}\ne0$, Proposition~\ref{prop:transition} and
Corollary~\ref{cor:support} give
\[
 A\preceq B\preceq C,\qquad S(C)\subseteq S(B)\subseteq S(A),
 \qquad A_\epsilon\preceq B_\epsilon\preceq C_\epsilon
\]
with equal lengths in each parity. Thus $C\in\cI_A$. The equations
\eqref{eq:transition} for $B\in\cI_A$ form a closed system
\[
 (Q_B)_{B\in\cI_A}=\mathbf M_A(\ch L_C)_{C\in\cI_A},\qquad
 \mathbf M_A=(M_{B,C})_{B,C\in\cI_A}.
\]
The diagonal entries are one. Every nonzero off-diagonal entry
has $B\prec C$ and hence $\wt B<\wt C$. It follows that
$\mathbf V=\mathbf M_A-\mathbf I_m$ is strictly upper triangular.
In particular $\mathbf V^m=0$ and
\[
 \mathbf M_A^{-1}=\sum_{j=0}^{m-1}(-1)^j\mathbf V^j.
\]
The $(A,B)$ entry of $\mathbf V^j$ sums the products of transition
entries over the length-$j$ chains in \eqref{eq:chain}. Taking the
first row of the inverse gives
\begin{equation}\label{eq:inversion}
 \ch L_n(\lambda)=\sum_{B\in\cI_A}a_{A,B}Q_B .
\end{equation}
Substituting $Q_B=P H_B/\Delta$ from \eqref{eq:H} and then
\eqref{eq:paired} gives \eqref{eq:character}. Substituting
\eqref{eq:Q} instead gives \eqref{eq:polynomial}.

To evaluate the character at the identity, put
$\Phi_v=\Alt(x^v)/\Delta$ for any $v\in\Z^n$. This is a Laurent
polynomial by the divisibility argument following \eqref{eq:H}.
Choosing $x_ix_j$ in the factors indexed by $F$ and $1$ elsewhere
in \eqref{eq:Q} gives
\begin{equation}\label{eq:subset}
 Q_B=\sum_{F\subseteq E_B}\Phi_{B+d(F)} .
\end{equation}
It is essential to evaluate the quotient $\Phi_v$ before setting
the variables equal. Put $x_i=t^{i-1}$ for real $t>1$. The numerator
is a Vandermonde determinant in $t^{v_1},\ldots,t^{v_n}$, so
\begin{align*}
 \Phi_v(1,t,\ldots,t^{n-1})
 &=\frac{\det\bigl((t^{v_j})^{i-1}\bigr)_{i,j=1}^n}
         {\det\bigl((t^{j-1})^{i-1}\bigr)_{i,j=1}^n}
        =\prod_{i<j}\frac{t^{v_j}-t^{v_i}}{t^{j-1}-t^{i-1}}.
\end{align*}
For any integer $u$, $t^u=1+u(t-1)+O((t-1)^2)$ at $1$. Hence
\begin{equation}\label{eq:signed}
 \Phi_v(1,\ldots,1)=W(v),\qquad
 W(v):=\prod_{i<j}\frac{v_j-v_i}{j-i}.
\end{equation}
This calculation allows negative exponents and arbitrary orders of
the entries. If two entries agree, the determinant is identically
zero. Applying \eqref{eq:signed} to \eqref{eq:subset} and then
\eqref{eq:inversion} proves \eqref{eq:dimension}, since the ordinary
character at the identity is the sum of both parity dimensions.
\end{proof}

The terminology in \eqref{eq:character} refers to the alternating
sum over the even Weyl group with odd factors in the denominator.
For each $(i,j)\in K_B$ the factor is $1+e^{-\beta}$ for
$\beta=-\eps_i-\eps_j$, a root of $\g_{-1}$. No two of these
roots share an index. More explicitly, if
$R_{\bar0}=\prod_{i<j}(1-x_i/x_j)$ and
$R_{\bar1}=\prod_{i<j}(1+x_ix_j)$, then the common prefactor is
\[
 \frac{P}{\Delta}=\frac{R_{\bar1}}{x^\rho R_{\bar0}}.
\]

One can compute the coefficients without listing the chains.
Separating the last step in \eqref{eq:chain} gives
\begin{equation}\label{eq:recursion}
 a_{A,A}=1,\qquad
 a_{A,B}=-\!\!\sum_{\substack{C\in\cI_A\\ A\preceq C\prec B}}
                a_{A,C}M_{C,B}\quad(B\ne A).
\end{equation}
This uses one row of the inverse. It is enough for both parts of the
theorem. The determinant in Cramer's rule gives the equivalent
expression obtained by replacing the first column of $\mathbf M_A$
by $(Q_B)_{B\in\cI_A}$, since $\det\mathbf M_A=1$.

\subsection{Constant and strictly increasing weights}

If $\lambda=(a,\ldots,a)$, the diagram $A$ has only one run.
Then $\cI_A=\{A\}$ and $E_A=\varnothing$. Consequently
\[
 \ch L_n(a,\ldots,a)=(x_1\cdots x_n)^a,\qquad
 \dim L_n(a,\ldots,a)=1 .
\]
In particular the trivial character in the introduction is obtained
in one term.

If $\lambda_1<\cdots<\lambda_n$, then $J_A=\varnothing$ and
$Q_A=\ch\nabla_A$. We can see directly from \eqref{eq:decomposition}
why the thin Kac module is simple. Suppose $A\in T(C)$ and a cap of
$C$ has children. Choose an innermost such cap $c$, so all its
children are short and their right endpoints are forced. Choosing
$r_c$ gives the neighbor of the last child's right endpoint.
Choosing $\ell_d$ for a child $d$ gives the neighbor of $r_d$.
Either choice puts adjacent dots in $A$, a contradiction. Hence all
caps are short, $T(C)=\{C\}$, and $C=A$. This gives the typical
character of \citet[Lemma~3.4.1]{BDE}. Evaluating $P$ at the identity
and applying \eqref{eq:signed} gives the dimension. Explicitly,
\[
 \ch L_n(\lambda)=P\frac{\Alt(x^A)}{\Delta},\qquad
 \dim L_n(\lambda)=2^{\binom n2}
       \prod_{i<j}\frac{\lambda_j-\lambda_i+j-i}{j-i}.
\]

\subsection{A character and its dimension in rank four}\label{subsec:four}

Take $\lambda=(0,0,1,1)$. The two starts are $0$ and $3$.
If both occur, the first run has length at most two. A single run
at $0$ would end too early. The three length vectors $(2,2)$,
$(1,3)$ and $(0,4)$ give
\[
 \cI_A=\{A,B,C\},\qquad
 A=(0,1,3,4),\quad B=(0,3,4,5),\quad C=(3,4,5,6).
\]
For $M_{A,B}$ the two edge labels are $0,3$. In Fig.~\ref{fig:caps}
the short caps $(-1,0)$ and $(2,3)$ must be matched to their parents.
The corresponding intervals $(-1,0]$ and $(2,3]$ force the two labels.
The right choices give $D_*=A$, so $M_{A,B}=1$.

The caps of $C$ form the chain
\[
 (2,3),\quad(1,4),\quad(0,5),\quad(-1,6)
\]
from the innermost to the outermost. For $M_{A,C}$ the matched
children have intervals $(2,3]$ and $(0,5]$. Both contain $3$ and
neither contains $0$. Thus $M_{A,C}=0$. For $M_{B,C}$ the singletons
$3$ and $0$ fix the innermost and outermost caps, respectively. The
remaining edge has interval $(1,4]$, which admits the label $3$.
Now $D_*=B$, so $M_{B,C}=1$. We obtain
\[
 \mathbf M_A=\begin{pmatrix}1&1&0\\0&1&1\\0&0&1\end{pmatrix},
 \qquad
 (a_{A,A},a_{A,B},a_{A,C})=(1,-1,1).
\]
The term at $C$ comes solely from the chain $A\prec B\prec C$.

In \eqref{eq:character} we have $\gamma_A=A$, $\gamma_B=B$ and
$\gamma_C=(3,4,3,4)$, with $f_A=f_B=1$ and $f_C=2$. Hence
\begin{equation}\label{eq:rankfour}
 \ch L_4(0,0,1,1)=\frac{P}{\Delta}\Alt\left(
 \frac{x^A+\tfrac12 x^{(3,4,3,4)}}{(1+x_1x_2)(1+x_3x_4)}
 -\frac{x^B}{1+x_3x_4}\right).
\end{equation}
To evaluate \eqref{eq:dimension}, group the subsets in each row by
their cardinality. For $X\in\{A,B,C\}$ write
$W_j(X)=\sum_{F\subseteq E_X,\,\#F=j}W(X+d(F))$.
The resulting integers are given in Table~\ref{tab:rankfour}.

\begin{table}[htbp]
\centering
\caption{Contributions to the dimension for $\lambda=(0,0,1,1)$}
\label{tab:rankfour}
\begin{tabular}{@{}crrrrrrr@{}}
\toprule
$X$ & $a_{A,X}$ & $W_0(X)$ & $W_1(X)$ & $W_2(X)$ &
$W_3(X)$ & $W_4(X)$ & $Q_X(1,1,1,1)$\\
\midrule
$A$ & $1$  & 6 & 15 & 20 & 15 & 6 & 62\\
$B$ & $-1$ & 10 & 15 & 6 & 1 & 0 & 32\\
$C$ & $1$  & 1 & 0 & 0 & 0 & 0 & 1\\
\bottomrule
\end{tabular}
\end{table}

For instance, the four available pairs for $A$ are $13,14,23,24$,
where $ij$ denotes $(i,j)$. Choosing two gives the six lists
\[
 \begin{array}{lll}
 (2,1,4,5),&(1,2,5,4),&(1,2,4,5),\\
 (1,2,4,5),&(1,2,3,6),&(0,3,4,5).
 \end{array}
\]
The first four give $-6-6+6+6=0$ in \eqref{eq:signed}. The last
two give $10+10=20$. For $B$ the pairs are $12,13,14$. If $1j$
is selected but $1(j+1)$ is omitted for $j=2$ or $3$, the resulting
list has equal entries in positions $j,j+1$. The only surviving choices
are therefore the four final segments, including the empty set.
Summing the last column with the indicated coefficients gives
\[
 \dim L_4(0,0,1,1)=62-32+1=31 .
\]

One can also read off the restriction to $\gl(4)$. For increasing
$D$ let $s_D=\Phi_D$ be the corresponding even character. In
\eqref{eq:subset} the same six lists give cancellation of four
copies of $s_{(1,2,4,5)}$ with signs $-,-,+,+$. Collecting the
remaining terms yields
\[
 \begin{aligned}
 Q_A&=s_A+s_{(0,2,3,5)}+s_{(1,2,3,6)}+T,\\
 Q_B&=T+s_C,\qquad Q_C=s_C,\qquad
 T=s_B+s_{(1,3,4,6)}+s_{(2,3,5,6)}.
 \end{aligned}
\]
Thus $Q_A-Q_B+Q_C$ is the sum of the first three characters in
the first line. Their dimensions are $6,15,10$, respectively, again
giving $31$.

\subsection{A negative transition coefficient}

For $A=(0,2,3,4,5)$ there is just one further diagram
$B=(2,3,4,5,6)$ in $\cI_A$. Its choice sets are
\[
 \{2\},\quad\{1,3\},\quad\{0,4\},\quad\{-1,5\},\quad\{-2,6\}.
\]
The singleton $0$ is forced. All other positions must be at least
$2$, leaving only $D=(0,2,3,5,6)$. Its two pairs have label $2$,
so $M_{A,B}=(-1)^{(16-14)/2}=-1$. Hence $\ch L_A=Q_A+Q_B$.

This sign also appears in the expansion of $Q_A$. To obtain a
permutation of $B$ one must choose three of the four factors indexed
by $(1,j)$, $2\le j\le5$. The first exponent then equals $3$, so
the second must stay at $2$. The unique selection gives
\[
 x^A(x_1x_3)(x_1x_4)(x_1x_5)=x^{(3,2,4,5,6)},\qquad
 \Phi_{(3,2,4,5,6)}=-s_B.
\]
The coefficient $-1$ of the determinant square shows that $Q_A$
cannot be the character of a module. The negative term disappears on adding $Q_B=s_B$. As in rank four, the chosen second indices must form a final segment
to avoid repeated exponents. The segments of sizes two and four
give $(2,2,3,5,6)$ and $(4,3,4,5,6)$, respectively. Only the empty
set and $\{(1,5)\}$ remain after cancellation. Consequently
\[
 \ch L_A=s_{(0,2,3,4,5)}+s_{(1,2,3,4,6)},\qquad
 \dim L_A=(5+5-1)+1=10.
\]

\section*{Statements and Declarations}

\noindent\textbf{Funding}\quad This work was supported by the National Natural Science Foundation of
China (Grant No.~12671036).

\medskip
\noindent\textbf{Competing interests}\quad 
The authors declare that they have no competing financial or non-financial
interests relevant to this work.

\medskip
\noindent\textbf{Use of generative AI}\quad During the preparation of this manuscript, the authors used ChatGPT (OpenAI) to discuss mathematical arguments and to assist with the drafting and editing of the text, including the presentation of proofs. All mathematical statements, arguments, calculations and references were independently checked by the authors, who take full responsibility for the final manuscript.

\end{document}